\documentclass[11pt,a4paper,reqno]{amsart}
\usepackage[margin=23mm]{geometry}
\usepackage{lmodern,amssymb,booktabs,microtype}
\usepackage[hidelinks]{hyperref}
\hypersetup{pdftitle={More than one quarter of primes are non-Wolstenholme},
  pdfauthor={Vitaliy Ogarko},
  pdfkeywords={Wolstenholme primes, Bernoulli numbers, determinant method, prime density}}
\newtheorem{theorem}{Theorem}
\newtheorem{lemma}[theorem]{Lemma}

\newtheorem{proposition}[theorem]{Proposition}
\newcommand{\A}{\mathcal A}
\newcommand{\Dopt}{D_{\mathrm{opt}}}
\newcommand{\W}{\mathcal W}
\newcommand{\N}{\mathcal N}
\newcommand{\F}{\mathbb F}
\newcommand{\Z}{\mathbb Z}
\newcommand{\LL}{\mathcal L}
\newcommand{\dd}{\mathrm d}
\newcommand{\T}{^{\mathsf T}}
\newcommand{\rank}{\operatorname{rank}}
\newcommand{\reg}{\operatorname{Reg}}

\newcommand{\ind}{\mathbf1}
\allowdisplaybreaks[1]
\title[Non-Wolstenholme primes]{More than one quarter of primes\\ are non-Wolstenholme}
\author{Vitaliy Ogarko}
\address{School of Earth and Oceans,
The University of Western Australia, Perth, Australia}
\email{vitaliy.ogarko@uwa.edu.au}
\thanks{ORCID \href{https://orcid.org/0000-0003-2487-109X}{0000-0003-2487-109X}}
\date{21 December 2026}
\begin{document}
\begin{abstract}
We prove that the lower natural density of non-Wolstenholme primes
among the primes exceeds $0.29463231207$. The lower relative densities with
weights $(\log p)/p$ and $1/p$ both exceed $0.4185982828$, as does the
upper natural density. The same bounds hold if, at each cutoff, we
choose a single rational target of polynomially bounded height and
count the primes for which $B_{p-3}$ differs from this target modulo $p$.
The lower limit of the proportion of primes in $(x,3x]$ that are
non-Wolstenholme exceeds $0.04148$. We pair reflected nodes in Bachmann's determinant
and vary the proportion of nodes carrying double poles. We determine
the best common lower bound that the resulting inequalities
imply for the two weighted densities. We locate the corresponding
optimum for the lower natural density to within
$2.2\cdot10^{-10}$.
\end{abstract}
\maketitle

\section{Introduction}
For every odd prime $p$, Babbage \cite{Babbage} proved that
$\binom{2p-1}{p-1}\equiv 1\pmod{p^2}$.
Wolstenholme \cite{Wolstenholme} raised the modulus to $p^3$ for $p\ge5$.
A prime $p\ge5$ is called a \emph{Wolstenholme prime} if the congruence
holds modulo $p^4$. Write $B_n$ for the $n$th Bernoulli number and $B_n(x)$ for
the $n$th Bernoulli polynomial.
Glaisher's results \cite[\S39]{G1}, \cite[\S8]{G2} give
\[
 \binom{2p-1}{p-1}\equiv 1-\frac23p^3B_{p-3}\pmod{p^4}
 \qquad(p\ge5).
\]
Thus a prime $p\ge5$ is a Wolstenholme prime if and only if it divides the numerator
of $B_{p-3}$. Let $\W$ be the set of Wolstenholme primes $p>5$ and
let $\N$ be the set of all other primes $p>5$.
Let $\pi(x)$ count the primes up to $x$ and write
$N(x)=\#\{p\le x:p\in\N\}$.
\begin{theorem}\label{main}
We have
\[
 \liminf_{x\to\infty}\frac{N(x)}{\pi(x)}>0.29463231207,\qquad
 \liminf_{x\to\infty}
 \frac{\sum_{p\le x,\,p\in\N}w(p)}{\sum_{p\le x}w(p)}
 \ \ge\ q_*=0.41859828281402\ldots
\]
for each of $w(p)=(\log p)/p$ and $w(p)=1/p$, where $q_*$ is given by \eqref{qstar}.
\end{theorem}

McIntosh \cite[p.~387]{McI} verified that $16843$ and $2124679$ are
the only Wolstenholme primes below $2\cdot10^8$. Booker, Hathi, Mossinghoff
and Trudgian \cite[Theorem~1.1]{BHMT} extended the search to $10^{11}$
and found no others. Using Matsusaka's determinant method
\cite{Matsusaka}, Bachmann \cite{B} proved that $\N$ is infinite.

For a fixed rational $\beta$, Tuma \cite[Theorem~1, p.~2]{T}
considers primes at which $B_{p-3}\not\equiv\beta\pmod p$.
For this congruence we restrict attention to primes $p>5$
that do not divide the denominator of $\beta$ in lowest terms.
Under the heading
``Main candidate theorem'' he proposes lower bounds of approximately
$0.188826$ for the lower natural density, $0.260581$ for the lower
relative density with weight $1/p$ and $0.263493$ for the upper
natural density. For $\beta=0$ this gives precisely the set $\N$. Tuma also considers moving targets
and multiplicative intervals \cite[Theorem~7 and Proposition~15]{T}.
We treat fixed rational targets starting in Section~\ref{sec:mixed}.

Tuma's main construction uses the endpoint $p/6$ and a variable cutoff.
To estimate the rank after rescaling, he uses pole cancellation,
reflected pairs and Schur complements \cite[Sections~3--4]{T}.
We work with Bachmann's interval $(p/4,p/3)$ and compute the three
types of paired blocks that arise for this interval. Their determinants
are units at every prime $p>23$. In the full matrix, eliminating a pair changes at most
the coefficient of an evaluation already present. In particular, when
$m=\ell-1$ for a prime $\ell>23$, the full determinant is nonzero
regardless of the value of $B_{\ell-3}$ modulo $\ell$.
We first derive the local formulas when every node carries a double
pole and then apply them to the smaller blocks.

For the main result we retain poles of both orders at an initial
proportion $h$ of the nodes and only simple poles at the remaining
nodes. The resulting matrix has corank at most two over $\mathbb Q$.
We can therefore choose a nonzero minor at each cutoff. We also obtain
additional divisibility at primes below the cutoff
(Sections~\ref{sec:mixed} and~\ref{sec:more}).

We combine the inequalities for $1/3\le h\le1$ at several scales,
allowing scales beyond the counting cutoff as in \cite{O}.
For $h=1$, a single scale gives the bound $485/1932>1/4$
for the lower natural density.
Proposition~\ref{unique} determines the best single scale for this kernel.
Theorems~\ref{optlog} and~\ref{optimal} determine the best lower
bounds for the weighted and natural densities that follow from
this family of inequalities. For successive non-Wolstenholme
primes $q_j$, we obtain
$\limsup q_{j+1}/q_j<2.771$ (Section~\ref{sec:intervals}).
Theorem~\ref{moving} in Section~\ref{sec:move} allows the target to vary with the cutoff.

Using a congruence of Stafford and Vandiver \cite[eq.~(9)]{SV},
McIntosh \cite[Theorem~2]{McI} expressed $B_{p-3}$ modulo $p$ as
$21^{-1}\sum_{p/6<t<p/4}t^{-3}$ for $p\ge11$. We use the adjacent interval.
Put $S_p=\Z\cap(p/4,p/3)$ and $s_p=|S_p|=p/12+O(1)$.
As Bachmann \cite[proof of Lemma~1(i)]{B} observes, the second
congruence in the proof of Seki's Proposition~3 \cite{Seki} gives, for $p>5$,
\begin{equation}\label{cubic}
 T_p=\sum_{t\in S_p}t^{-3}\equiv 5B_{p-3}\pmod p.
\end{equation}
For completeness, put $r=p-3$. Modulo $p$, each summand is congruent
to $t^{r-1}$. For $j=3,4$, the argument $\lfloor p/j\rfloor+1$ reduces
to $1/j$ or $1-1/j$. Also, $B_r(1-x)=B_r(x)$ since $r$ is even.
The power-sum formula therefore gives
$T_p\equiv(B_r(1/3)-B_r(1/4))/r$. By the multiplication formula for Bernoulli polynomials, the two
values in the numerator are, respectively, $(3^{1-r}-1)/2$ and
$2^{-r}(2^{1-r}-1)$ times $B_r$. These factors reduce to $13$ and $28$.
This proves \eqref{cubic}.

\subsection*{The matrix}
Let $m$ be a positive integer. For $a=1,\ldots,m$ and $r=1,2$, set
\[
 E_{a,r}(z)=(z+a)^{-r}+(-1)^r(z-a)^{-r},\quad
 O_{a,r}(z)=(z+a)^{-r}-(-1)^r(z-a)^{-r}.
\]
We also define $O_{a,r}$ by the same formula for $r=3,4$.
The functions $E_{a,r}$ are even and the $O_{a,r}$ are odd.
For $r,s\in\{1,2\}$, the product $H=E_{a,r}O_{b,s}$ is a
proper odd rational function with poles of order at most four.
It therefore has a unique expansion $\sum c_{u,k}O_{u,k}$,
where $1\le u\le m$, $1\le k\le4$ and $c_{u,k}$ is the
coefficient of $(z+u)^{-k}$ at $-u$.

Define the linear functional $\LL$ by
\[
 g_k(u)=\LL(O_{u,k})=\sum_{\substack{1\le e<3u\\(e,3)=1}}(3/e)^k
             -\sum_{\substack{1\le e<4u\\(e,4)=1}}(4/e)^k .
\]
For $j=3,4$, the numbers $|ji-1|$ for $i\in\Z$ run once over the positive
integers coprime to $j$.
We thus recover Bachmann's matrix \cite[Section 2]{B}. Write
\[
 K_{ar,bs}=\LL(E_{a,r}O_{b,s}),\quad
 L_a=\operatorname{lcm}(1,\ldots,\max(m+a,4a)),\quad
 D_{ar,ar}=L_a^r,\quad A_m=DKD
\]
with $D$ diagonal. By \cite[Lemma 4]{B}, $A_m$ is integral and, for
$\Delta_m=\det A_m\ne0$,
\begin{equation}\label{height}
 \log|\Delta_m|\le(13+o(1))m^2.
\end{equation}
Each denominator in $g_k(a)$ divides
$L_a^k$. Consider a pole $\xi$ of the row factor and a distinct pole
$\eta$ of the column factor. The integer $|\xi-\eta|$ is at most
$a+b$ and divides both $L_a$ and $L_b$. In the product
$(z-\xi)^{-r}(z-\eta)^{-s}$ the coefficient of $(z-\xi)^{-k}$,
$1\le k\le r$, is
\[
 (-1)^{r-k}\binom{s+r-k-1}{r-k}(\xi-\eta)^{-(r+s-k)}.
\]
The factor $L_a^k$ clears $g_k(a)$ and $L_a^{r-k}L_b^s$ clears this
coefficient. The same argument applies at the column pole. At a common
pole the product has order $r+s$ and $L_a=L_b$.

The partial fraction coefficients at distinct poles are bounded, and $g_k(a)=O(m)$
uniformly for $1\le k\le4$. Thus the entries of $K$ are $O(m)$.

Expanding the determinant gives $\log|\det K|\le C_1m\log(2m)$
for an absolute constant $C_1$ when $\det K\ne0$. The prime number
theorem in the form $\log\operatorname{lcm}(1,\ldots,n)=n+o(n)$ gives
\[
 2\log\det D=6\sum_{a=1}^m\log L_a
  =6m^2\int_0^1\max(1+t,4t)\,\dd t+o(m^2)=13m^2+o(m^2).
\]
The error is uniform since the arguments of the least common multiples
lie between $m$ and $4m$. This proves \eqref{height}.

\section{Changes of basis at a prime}
Fix a prime $p>m$, $p>23$ and put $R=\Z_{(p)}$.
Write $v_p$ for the $p$-adic valuation and $\F_p$ for the field of $p$ elements. Whenever both nodes
$a,b=p-a$ occur, we pair them, taking $a<b$. The unpaired nodes are
precisely $1,\ldots,U$, where $U=\min(m,p-m-1)<p/2$.
Let $c$ be the number of pairs.
Divide the unpaired nodes into three groups with counts
\[
 o=\#\{u<p/4\},\quad d=\#\{p/4<u<p/3\},\quad h=\#\{u>p/3\}
 \qquad(1\le u\le U).
\]
Thus $2m=4c+2(o+d+h)$. We call the nodes in these groups ordinary,
middle and high, respectively.
In Sections~2--5, $h$ denotes the number of high nodes.
From Section~6 onwards it again denotes the proportion
of nodes carrying double poles.

For $u\le U$ we have $m+u<p$, so
$p\mid L_u$ if and only if $4u>p$. For either member $u$ of a pair
we have $m+u\ge p$. Since $4m<p^2$, the $p$-part of $L_u$ is $1$
at an ordinary node and $p$ at every other node.

We remove the unit factors from $D$ on both sides. At a middle node
only the second sum in $g_k(u)$ contains a term whose denominator is
divisible by $p$. This term corresponds to the shift $z+u=p/4$,
at which the principal part $1/(z+u)-(p/4)/(z+u)^2$ vanishes.
We therefore subtract a quarter of the second scaled row from the
first and divide the resulting row by $p$. We perform the same
operations on the columns. For $X=E$ or $O$, the resulting functions are
\begin{equation}\label{change}
 X_{u,1}-(p/4)X_{u,2},\qquad p^2 X_{u,2}.
\end{equation}
At the ordinary nodes below $p/4$ the functions are unchanged.
At the $h$ high nodes and at all paired nodes they are
$pX_{u,1},p^2X_{u,2}$. Denote the transformed matrix by $M$.
We prove in Sections~3 and~4 that $M$ is $p$-integral.
For $\Delta_m\ne0$ this gives
\begin{equation}\label{cost}
 v_p(\Delta_m)=2d+v_p(\det M)\ge 2d+2m-\rank_{\F_p}(M\bmod p).
\end{equation}
Indeed, the row and column divisions remove exactly $2d$ factors of $p$.
If the reduction of $M$ has rank $q$, invertible row operations over
$\F_p$ make the last $2m-q$ rows zero. Lifting these operations to $R$
multiplies the determinant by a unit. We can then factor $p$ out of
each of these rows.

\section{The unpaired block}\label{sec:unpaired}
Let $X(z)$ and $Y(z)$ be the column vectors of transformed even and
odd functions, respectively, at the unpaired nodes. Let $J$ be the
matrix whose entries are one in the two off-diagonal positions of
each ordinary $2\times2$ diagonal block and zero elsewhere.
Put $V(z)=X(z)Y(z)\T$. We claim that the unpaired block satisfies
\begin{align}
 M_{UU}\equiv {}&
 \sum_{\substack{t\in S_p\\t>U}} V(t)
 -\sum_{\substack{u\in S_p\\u\le U}} V(-u+p/4) \notag\\
 &+\sum_{p/3<u\le U}\big[V(-u+p/3)
                    -V(-u+p/4)\big]-2T_pJ\pmod p .
 \label{unpaired}
\end{align}
Each value of $V$ has rank at most one. The first two sums in
\eqref{unpaired} contain one term for each $t\in S_p$.
If $t\le U$, then $t$ is a pole and the corresponding
term in the second sum is $-V(-t+p/4)$.
We first omit the terms in the definition of $\LL$
whose denominators are divisible by $p$.

\subsection*{Shifting the interval}
Since $4U<2p$, the only possible multiple of $p$ in either sum
defining $g_k(u)$ for $u\le U$ is $p$ itself.
We write $\ind_A$ for the indicator of a condition or set $A$.
Set
\[
 g_k^0(u)=g_k(u)-p^{-k}(3^k\ind_{3u>p}-4^k\ind_{4u>p})\in R .
\]
Write $\reg_t H$ for the constant term in the Laurent expansion of
$H$ at $t$. This is $H(t)$ when $H$ is regular at $t$. We claim that
\begin{equation}\label{reg}
 \sum_{t\in S_p}\reg_t O_{u,k}
 \equiv g_k^0(u)+(1-(-1)^k)\sum_{t\in S_p}t^{-k}\pmod p .
\end{equation}
Put $\eta=(-1)^k$, $h_j=\lfloor p/j\rfloor$ and $f(n)=n^{-k}$ for
$n\ne0$, with $f(0)=0$. Thus $\reg_t O_{u,k}=f(t+u)-\eta f(t-u)$,
even when $t=u$. Since $u<p/2$ and $t<p/3$, every nonzero argument
is a unit. For $j=3,4$ put
\[
 W_j=\sum_{n=h_j+1}^{h_j+u}f(n)
           +\eta\sum_{n=h_j-u+1}^{h_j}f(n).
\]
The shift by $u$ adds the first sum in $W_3$ and
subtracts the first sum in $W_4$. The shift by $-u$
adds terms at the lower endpoint and removes them at
the upper endpoint. Multiplication by $-\eta$ therefore
gives the second sum in $W_3$ minus the second sum in
$W_4$. Hence
\[
 \sum_{t\in S_p}\reg_t O_{u,k}
   =(1-\eta)\sum_{t\in S_p}t^{-k}+W_3-W_4 .
\]
If the endpoint intervals overlap, the common terms cancel.

As $n$ runs through the two intervals in $W_j$, $e=|jn-p|$ runs once
through the positive integers $e<ju$ coprime to $j$. Indeed, the two
intervals give the two distinct reduced residue classes $-p$ and $p$
modulo $j$. Above $p/j$ we have $jn\equiv e\pmod p$, and below it
$jn\equiv-e\pmod p$. For $e\ne p$ the summand in either interval is
therefore congruent to $(j/e)^k$, since the factor $\eta$ cancels the
sign in the lower interval. The term $n=0$, when present, corresponds
to $e=p$ and contributes zero. This proves \eqref{reg}.

\subsection*{The cubic term}
Fix an entry $H=X_iY_{i'}$ of $V$ and write $H=\sum_{u,k}c_{u,k}O_{u,k}$.
The poles $\pm u$ at the unpaired nodes are distinct modulo $p$
since $2U<p$. Hence $c_{u,k}\in R$. Only $k=1,3$ contribute to the
second term on the right of \eqref{reg}. The coefficient of $z^{-1}$
in the expansion at infinity is $2\sum_u c_{u,1}$. It vanishes
since $H=O(z^{-3})$.
At $-u$, let $a_1,a_2$ and $b_1,b_2$ be the coefficients of
orders one and two in the principal parts of $X_i$ and $Y_{i'}$,
respectively. Then $c_{u,3}=a_1b_2+a_2b_1$. At an ordinary node
this gives the two off-diagonal entries of $J$. At every other
unpaired node, both $a_2$ and $b_2$ belong to $pR$. Consequently
\[
 \sum_{u,k}c_{u,k}g_k^0(u)
 \equiv\sum_{t\in S_p}\reg_t H-2T_pJ_{ii'}\pmod p .
\]

\subsection*{Restoring the singular terms}
Write $H=P_u+G_u$ at $-u$, with $P_u$ the principal part and $G_u$
regular there. Put $z_{u,j}=-u+p/j$ for $j=3,4$.
Since $P_u(z_{u,j})=\sum_k c_{u,k}(j/p)^k$, the terms removed from
$\LL(H)$ at $u$ sum to
\[
 \ind_{3u>p}P_u(z_{u,3})-\ind_{4u>p}P_u(z_{u,4}).
\]
In $G_u$ each remaining pole $\xi$ satisfies $-u-\xi\in R^\times$.
The expansion of $(z-\xi)^{-k}$ at $-u$ thus has coefficients in $R$.
At $z_{u,j}$ each such fraction has a unit denominator and is congruent
modulo $p$ to its value at $-u$. Hence
$G_u(z_{u,j})\equiv G_u(-u)\pmod p$. It remains to consider the
principal parts, whose denominators may be divisible by $p$.

For $u\in S_p$ with $u\le U$, the principal parts in \eqref{change}
at $z_{u,4}$ have values $4/p-(p/4)(4/p)^2=0$ and $16$.
The terms from the opposite pole and from all other nodes are regular
with unit denominators. Both factors of $H$ are therefore integral at
$z_{u,4}$, as are $H(z_{u,4})$ and $P_u(z_{u,4})=H(z_{u,4})-G_u(z_{u,4})$.
By oddness, $\reg_u H=-G_u(-u)$, so
\[
 \reg_u H-P_u(z_{u,4})
 =-H(z_{u,4})+G_u(z_{u,4})-G_u(-u)
 \equiv-H(z_{u,4})\pmod p .
\]

At a high node the singular summand of the scaled function of order $r$
has value $p^r(p/j)^{-r}=j^r$ for $j=3,4$. As above, both evaluations
and both principal parts are integral. The regular parts cancel
modulo $p$ on subtraction, so
\[
 P_u(z_{u,3})-P_u(z_{u,4})
 \equiv H(z_{u,3})-H(z_{u,4})\pmod p .
\]
Finally, for $t\in S_p$ with $t>U$,
all $t\pm u$ are units, so $\reg_t H=H(t)\in R$.
This proves the integrality of $M_{UU}$ and \eqref{unpaired}.

\section{The paired blocks}
For $a<b=p-a$, the poles $-a$ and $+b$ coincide modulo $p$.
In the coordinate $w=(z+a)/p$ they lie at $0$ and $1$, respectively.
Since each product of an even and an odd function is odd, its
principal parts at $+a$ and $-b$ follow by reflection.

\subsection*{Principal parts at the pair}
Order the indices as $(a,1),(a,2),(b,1),(b,2)$. Multiply row $(b,r)$
by $(-1)^r$ and column $(b,r)$ by $-(-1)^r$.
We retain the notation $M$ after making these sign
changes for every pair. With these signs, the
coefficient of $(z-b)^{-r}$ in each scaled function at $b$ is $p^r$.
Indeed,
\[
 p^r(z+a)^{-r}=w^{-r},\qquad p^r(z-b)^{-r}=(w-1)^{-r}.
\]
At both points the other denominators $z-a$ and $z+b$ are
units modulo $p$. Hence each of the two column vectors of local
functions, one even and the other odd in the original variable,
differs from
\[
 f=(1/w,\,1/w^2,\,1/(w-1),\,1/(w-1)^2)\T
\]
by functions regular at $0,1$ with Taylor coefficients in $pR$.
For example, $p^r(z-a)^{-r}=p^r(-2a+pw)^{-r}$ has this property at
both points. In a product of a regular remainder and a singular
factor, the latter has poles of order at most two.
Hence only the constant and linear Taylor coefficients
of the remainder can contribute to the principal part.
These coefficients belong to $pR$.

\subsection*{The local functional}
Write $P_iQ$ for the principal part of $Q(w)$ at $i=0,1$.
A term $\gamma w^{-k}$ with $\gamma\in R$ gives
$\gamma p^k(z+a)^{-k}$. In $\gamma p^kg_k(a)$ only terms with
denominators $e=lp$ can contribute modulo $p$. For $j=3,4$ these
contributions are $\epsilon_j\gamma(j/l)^k$, where $\epsilon_3=1$, $\epsilon_4=-1$,
$1\le l<ja/p$ and $(l,j)=1$. Thus we evaluate
$\gamma w^{-k}$ at $l/j$ with the indicated sign.

A term $\gamma(w-1)^{-k}$ gives $\gamma p^k(z-b)^{-k}$. By oddness of the
product in the original variable, the corresponding coefficient
at $-b$ is $-(-1)^k\gamma p^k$. Since
\[
 -(-1)^k\gamma(j/l)^k=-\gamma\big((1-l/j)-1\big)^{-k},
\]
we subtract the evaluation at $1-l/j$, now with $l<jb/p$.
The remaining denominators $l$ are units, so each contribution
is integral. We thus obtain the functional
\[
 \lambda(Q)=\sum_{(\epsilon,t)\in A}\epsilon(P_0Q)(t)
          -\sum_{(\epsilon,t)\in B}\epsilon(P_1Q)(t).
\]
In the following table the sign gives $\epsilon$ and the fraction
gives $t$. For example, $-1/4$ denotes $(-1,1/4)$.
\[
\renewcommand{\arraystretch}{1.12}\begin{array}{c|l|l}
 a/p & A & B\\ \hline
 (0,1/4)&\varnothing & +1/3,\ +2/3,\ -1/4,\ -3/4\\
 (1/4,1/3)& -1/4 &+1/3,\ +2/3,\ -3/4\\
 (1/3,1/2)& +1/3,\ -1/4&+2/3,\ -3/4
\end{array}
\]

For $j=3$ the possible values of $l$ are $1,2$, and for $j=4$ they
are $1,3$. At $a$ we retain the fractions $l/j<a/p$.
At $b$ we retain the fractions $l/j<b/p$ and reflect
them to $1-l/j>a/p$.
No equality occurs for $p>23$.
In the middle row only $(j,l)=(4,1)$ occurs at $a$.
Since $2/3<b/p<3/4$, the pairs $(3,1),(3,2),(4,1)$ occur at $b$.
After reflection these give $2/3,1/3,3/4$, respectively.

\subsection*{Interaction with other nodes}
Write $D_*=(\lambda(f_i f_j))_{ij}$ and $v=(\lambda(f_i))_i$.
The pair block reduces to $D_*$.
An unpaired function is regular at $-a$ and $b$. After the
substitution $z=-a+pw$, its Taylor expansions at both points
reduce to its value at $-a$ modulo $p$. Indeed, for such a
function $Z$, the Taylor coefficients of $Z(-a+pw)-Z(-a)$
belong to $pR$ at $w=0,1$, since $b=-a+p$ and the unpaired
function has no pole in this residue class modulo $p$. Thus even
at a double pole of $f_j$ the linear term contributes zero
modulo $p$. The local contribution of $Z$ against $f_j$ is
therefore $Z(-a)\lambda(f_j)=Z(-a)v_j$ modulo $p$.

At an unpaired pole $-u$ the Taylor coefficients of the paired
factor belong to $pR$, since its denominators are units and it
contains a factor of $p$. The Laurent coefficients of the product
therefore lie in $pR$, so the contribution from $g_k^0(u)$ vanishes
modulo $p$. At each of the shifted points in Section~\ref{sec:unpaired}
the unpaired factor is integral and the paired factor lies in $pR$.
Thus the product lies in $pR$ at each such point, as does its regular
part by the Laurent expansion. Subtracting the regular part shows
that the principal part also lies in $pR$. Hence
\[
 M_{aa}^{\rm pair}\equiv D_*,\qquad
 M_{U,a}\equiv X(-a)v\T,\qquad M_{a,U}\equiv vY(-a)\T\pmod p .
\]
Distinct pairs have disjoint pole classes modulo $p$. In the
coordinate of either pair the other factor is regular with coefficients
in $pR$, so the block between them vanishes modulo $p$. This completes
the proof that $M$ is $p$-integral. The ancillary program
\texttt{test\_matrix.py} checks this decomposition entry by entry
in finite examples using rational divided differences.

\section{Nonvanishing and local valuations}
For each pair we obtain
\begin{equation}\label{local}
\renewcommand{\arraystretch}{1.12}\begin{array}{c|c|r|r}
 a/p & v\T &\det D_* & v\T D_*^{-1}v\\ \hline
 (0,1/4)&(0,0,-5/6,235/36)&625/1296&0\\
 (1/4,1/3)&(-4,-16,1/2,19/4)&54625/16&-432/437\\
 (1/3,1/2)&(-1,-7,-1,7)&9025&0
\end{array}
\end{equation}
We verify \eqref{local} over the rationals. Denote $\lambda(w^{-i})$
by $u_i$ and $\lambda((w-1)^{-i})$ by $v_i'$ for $1\le i\le4$.
The two diagonal
$2\times2$ blocks are $(u_{i+j})$ and $(v'_{i+j})$ for $i,j=1,2$.
Partial fractions give the upper-right block
\[
 \begin{pmatrix}
 -u_1+v'_1 & u_1-v'_1+v'_2\\
 -u_1-u_2+v'_1&2u_1+u_2-2v'_1+v'_2
 \end{pmatrix}.
\]
The lower-left block is its transpose. For example, the first entry
of the upper-right block follows from
$1/(w(w-1))=-1/w+1/(w-1)$.

Only the middle row of \eqref{local} has a nonzero entry in the
last column. In this case $u_i=-4^i$ and
$v'_i=(-1)^{i+1}\big((3/2)^i+3^i-4^i\big)$. Substitution gives
\[
 D_*=\begin{pmatrix}
 -16&-64&9/2&1/4\\
 -64&-256&41/2&-81/4\\
 9/2&41/2&19/4&-269/8\\
 1/4&-81/4&-269/8&2719/16
 \end{pmatrix},\qquad
 D_*^{-1}v=\frac1{437}\begin{pmatrix}302\\-53\\-68\\-8\end{pmatrix}.
\]
The scalar product of the displayed solution with $v$ is $-432/437$.
In the first and third cases the solutions of $D_*x=v$ are
$(2,-1,0,0)\T$ and $(7,-1,-7,-1)\T/19$, respectively.
Each is orthogonal to the corresponding $v$. The three determinants in \eqref{local} are
$5^4/6^4$, $5^3\cdot19\cdot23/16$ and $5^2\cdot19^2$.
In particular, all three blocks are invertible modulo every prime $p>23$.

\begin{lemma}\label{nonzero}
For every prime $\ell>23$ and $m=\ell-1$, we have $\ell\nmid\Delta_m$.
\end{lemma}
\begin{proof}
Take $p=\ell$. Then $U=0$ and the nodes form $(\ell-1)/2$ pairs.
The blocks between distinct pairs vanish modulo $\ell$.
Thus $M$ reduces to a direct sum of the invertible blocks in
\eqref{local}. Since $d=0$, the change of basis involves no
division by $\ell$. Hence
$v_\ell(\Delta_m)=v_\ell(\det M)=0$.
\end{proof}

\subsection*{Eliminating the pairs}
For $p>\max(m,23)$ we work over $\F_p$. With the unpaired
indices first, write the reduction of $M$ as
\[
 \begin{pmatrix} M_{UU}&L\\ R'&D'\end{pmatrix},
\]
where $D'$ is the direct sum of the $c$ pair blocks. For $c>0$,
block row and column operations give
\[
 \begin{pmatrix} I&-L(D')^{-1}\\0&I\end{pmatrix}
 \begin{pmatrix}M_{UU}&L\\R'&D'\end{pmatrix}
 \begin{pmatrix} I&0\\-(D')^{-1}R'&I\end{pmatrix}
 =
 \begin{pmatrix} M_{UU}-L(D')^{-1}R'&0\\0&D'\end{pmatrix}.
\]
The outer matrices on the left are invertible. Hence
\[
 \rank_{\F_p} M=4c+\rank_{\F_p}\big(M_{UU}-L(D')^{-1}R'\big).
\]
For $c=0$ we take the correction to be zero. The contribution of
each pair to $L(D')^{-1}R'$ is
\[
 X(-a)v\T D_*^{-1}vY(-a)\T
   =(v\T D_*^{-1}v)V(-a).
\]
By \eqref{local} this contribution vanishes unless $a\in S_p$.
In that case $a>U$ since the node is paired. Thus $V(a)$ already
occurs in the first sum of \eqref{unpaired}.
Since $X$ is even and $Y$ is odd, $V(-a)=-V(a)$. The corresponding
term of the Schur complement is therefore
\[
 V(a)-(-432/437)V(-a)=(1-432/437)V(a)=\frac5{437}V(a).
\]
Thus eliminating the pairs introduces no new evaluation points.
The prime divisors $19$ and $23$ of $437$ were excluded in
Section~2. The condition $p>m$ already excludes them when $m\ge23$.

\subsection*{Counting the rank}
After elimination, the first two sums in \eqref{unpaired} still
contain a total of $s_p$ terms of rank at most one. Each high
node contributes two more such terms. The matrix $J$ has rank $2o$,
and its coefficient $-2T_p$ vanishes precisely for $p\in\W$
by \eqref{cubic}. Hence
\[
 \rank_{\F_p}M\le 4c+s_p+2h+2o\,\ind_{p\in\N}.
\]
Subtracting this bound from $2m=4c+2(o+d+h)$ shows that the nullity
is at least $2(o+d)-s_p$ when $p\in\W$ and at least $2d-s_p$ otherwise.
The nullity is nonnegative. Thus, for $\Delta_m\ne0$,
writing $z_+=\max(z,0)$, we obtain from \eqref{cost}
\begin{equation}\label{valuation}
 v_p(\Delta_m)\ge 2d+
 \begin{cases}
 (2(o+d)-s_p)_+,&p\in\W,\\
 (2d-s_p)_+,&p\in\N.
 \end{cases}
\end{equation}
The term $2d$ counts one row division and one column division by $p$
at each middle node. Each unit of nullity of the resulting $p$-integral
matrix $M$ gives a further factor of $p$.

\subsection*{When the rank bound is attained}
Suppose that $p\in\W$ and $s_p-d\le2o$. Then
\[
 \rank_{\F_p} M=4c+s_p+2h .
\]
Form the two evaluation matrices whose columns are
the values of $X$ and $Y$, respectively, at the
evaluation points of the Schur complement, taken in
the same order. The Schur complement is the product
of the first matrix, the diagonal matrix of signed
coefficients and the transpose of the second matrix.
Each evaluation matrix has $s_p+2h$ columns, and all
the diagonal coefficients are units, including $5/437$.
It therefore suffices to show that both evaluation
matrices have full column rank.

In either evaluation matrix the two scaled rows at a high
node $u$ vanish modulo $p$ except in the columns corresponding
to its two shifts. On these columns they give
$\left(\begin{smallmatrix}3&4\\9&16\end{smallmatrix}\right)$,
of determinant $12$. At a middle node the only nonzero entry
in the second row is $16$ in the column corresponding to its shift.
Thus in any linear relation among the columns the coefficients of
all shifted columns vanish. The remaining $s_p-d$ columns correspond
to $t\in S_p$ with $t>U$.

Put $z^2=x$. At each ordinary node $a$ the even functions span
the two fractions $(x-a^2)^{-1},(x-a^2)^{-2}$, since
$E_{a,1}=-2a/(x-a^2)$ and
$E_{a,2}=2/(x-a^2)+4a^2/(x-a^2)^2$. The odd functions span the same
space multiplied by $z$, since $O_{a,1}=2z/(x-a^2)$ and
$O_{a,2}=-4az/(x-a^2)^2$. With common denominator
$\prod_{a=1}^o(x-a^2)^2$ the numerators of the fractions span all
polynomials of degree less than $2o$, by partial fractions.
The remaining values of $t^2$ are distinct and avoid the poles.
Interpolation gives column independence for the even functions
and, since each $t$ is a unit, also for the odd functions.
This proves the rank formula, including the case in which no
columns remain. The formula makes no assertion about higher
powers of $p$ in the determinant.

\section{Mixed multiplicities and rational targets}\label{sec:mixed}
Let $\beta=\alpha/\delta$ be a fixed rational number in lowest terms,
with $\delta>0$. Put
\[
 \N_\beta=\{p>5:p\text{ prime},\ p\nmid\delta,\
 B_{p-3}\not\equiv\beta\pmod p\}.
\]
Following Tuma \cite[Proposition~16]{T}, replace $K$ by
$K_\beta=\delta K+10\alpha J_0$, where $J_0$ is block diagonal with
each block equal to $Q=\left(\begin{smallmatrix}0&1\\1&0\end{smallmatrix}\right)$.
Then $DK_\beta D$ is integral. Since $\alpha,\delta$ are fixed,
the entries of $K_\beta$ are $O_\beta(m)$. Hence \eqref{height}
also holds for the translated determinant whenever it is nonzero.

Take $p>\max(m,23)$ with $p\nmid\delta$. After removing the unit
factors, we find that the change of basis at a middle node sends $Q$ to
\[
 \begin{pmatrix}1&-p/4\\0&p^2\end{pmatrix}
 Q\begin{pmatrix}1&0\\-p/4&p^2\end{pmatrix}
 =\begin{pmatrix}-p/2&p^2\\p^2&0\end{pmatrix}.
\]
At each high or paired node the corresponding block is $p^3 Q$ up to
signs. Thus $J_0$ reduces to $J$ on the unpaired nodes and to zero
elsewhere. The evaluation terms in \eqref{unpaired} acquire the factor
$\delta$, and the coefficient of $J$ becomes
$-2\delta T_p+10\alpha\equiv10(\alpha-\delta B_{p-3})\pmod p$.

We may divide by $\delta$ locally. In particular,
Lemma~\ref{nonzero} holds for the translated matrix when
$\ell\nmid\delta$.

We now retain only simple poles on a final segment of the nodes.
This reduces the contribution of the denominators and changes
the rank calculation.
Fix $1/3\le h\le1$. Put $n=\lfloor hm\rfloor$, $r_a=1+\ind_{a\le n}$
and $N=m+n$. Restrict $DK_\beta D$ to
orders $1,\ldots,r_a$ on both sides. For any nonzero minor $M$ of
this integral matrix, with $H(\beta)=\max(2,|\alpha|,\delta)$, we have
\begin{equation}\label{mh}
 \log|M|\le (H_h+o(1))m^2+2m\log H(\beta),\qquad H_h=5+8h^2.
\end{equation}
Indeed, the unscaled entries are $O(mH(\beta))$ with an absolute
implied constant. As in the proof of \eqref{height}, the two
diagonal scalings together contribute at most
\[
 2\int_0^1\max(1+t,4t)\,\dd t+
 4\int_0^h\max(1+t,4t)\,\dd t=5+8h^2
\]
in units of $m^2$, up to an error of $o(1)$ independent of the target.
The two terms in the maximum agree at $t=1/3$. For $h\ge1/3$
the second interval of integration contains this point.
For $0\le h<1/3$ the cost would instead be $13/3+4h+2h^2$.
Our optimality statements concern only $1/3\le h\le1$.

\begin{lemma}\label{minor}
For every $m\ge3$ and $\beta\in\mathbb Q$ the restricted matrix has
rank at least $N-2$ over $\mathbb Q$.
\end{lemma}
\begin{proof}
\emph{The pairing.}
Remove the diagonal scalings and divide by $\delta$. The resulting
matrix represents the pairing $(E,O)\mapsto\LL_\beta(EO)$, where
\[
 \LL_\beta(O_{a,k})=\gamma_{a,k}:=g_k(a)+10\beta\ind_{k=3}.
\]
Indeed, the coefficient of $(z+a)^{-3}$ in the product of two
basis functions is one if both indices are at $a$ and their orders
sum to three, and zero otherwise. The product of the two principal
parts of order two is $(z+a)^{-4}$, while multiplication by a regular
factor cannot increase the order of a pole. Thus the change in the
matrix is exactly the restriction of $10\beta J_0$.

Put $D_0(y)=\prod_{a=1}^m(y-a^2)^{r_a}$. The even and odd spaces
spanned by the retained functions are respectively
\[
 \left\{\frac{P(z^2)}{D_0(z^2)}:\deg P<N\right\},\qquad
 \left\{\frac{zQ(z^2)}{D_0(z^2)}:\deg Q<N\right\}.
\]
Multiplication by $D_0(z^2)$ clears all poles and preserves parity. The even functions are $O(z^{-2})$ at infinity and the odd
ones are $O(z^{-1})$, giving the stated degree bounds. In either
family the coefficient of $(z+a)^{-i}$ at $-a$ singles out the basis
function indexed by $(a,i)$. The $N$ functions are therefore
independent, and each of the displayed spaces has dimension $N$.

Choose a polynomial $U(y)$ modulo $D_0^2$ by prescribing
\begin{equation*}
 U(z^2)\equiv\sum_{k=1}^{2r_a}\gamma_{a,k}(z+a)^{k-1}
                \pmod{(z+a)^{2r_a}}\qquad(1\le a\le m).
\end{equation*}
Since $y-a^2=(z+a)(z-a)$ and $z-a$ is a unit at $-a$, the
substitution $y=z^2$ identifies the two local polynomial rings
truncated at order $2r_a$. Thus each condition determines a residue class modulo
$(y-a^2)^{2r_a}$, and the Chinese remainder theorem applies.

For $H=EO$, the residue of $H(z)U(z^2)\,\dd z$ at $-a$ is
$\sum_k c_{a,k}\gamma_{a,k}$, where $c_{a,k}$ are the principal
coefficients of $H$ there. The sum over the negative poles is
therefore $\LL_\beta(H)$. Substituting
$H=zP(z^2)Q(z^2)/D_0(z^2)^2$ and using $\dd y=2z\,\dd z$ at
each pole, we obtain
\[
 \LL_\beta(H)=\frac12\sum_{a=1}^m\operatorname{Res}_{y=a^2}
        \frac{P(y)Q(y)U(y)}{D_0(y)^2}\,\dd y .
\]

\emph{The kernel.}
Let $P_0$ be the remainder of $QU$ modulo $D_0^2$. Replacing $QU$
by $P_0$ leaves the finite residues unchanged. Before multiplication by
$1/2$, their sum is the coefficient of $y^{-1}$ in the expansion of
$PP_0/D_0^2$ at infinity. If $\deg P_0<N$, this coefficient vanishes
for every $P$ of degree less than $N$. If $N\le d=\deg P_0<2N$, take
$P=y^{2N-1-d}$. The coefficient is then the leading coefficient
of $P_0$, which is nonzero. Thus the right kernel is identified with
the space of pairs
\[
 P_0\equiv QU\pmod{D_0^2},\qquad \deg P_0,\deg Q<N .
\]

For any two such pairs, $P_0\widetilde Q-\widetilde P_0Q$ is
divisible by $D_0^2$ and has degree less than $2N$, so it vanishes.
The coefficient of $y^{2N-2}$ is the determinant formed by the
two pairs of coefficients of degree $N-1$. These pairs therefore
span a space of dimension at most one. Requiring both coefficients
of degree $N-1$ to vanish thus imposes at most one independent
linear condition. On the resulting subspace the coefficient of
$y^{2N-4}$ gives the same conclusion in degree $N-2$. If the nullity were at least three, we could therefore choose
a nonzero pair with both degrees at most $N-3$. Necessarily $Q\ne0$.

\emph{A rational difference.}
Set $P_1(z)=P_0(z^2)$, $V(z)=Q(z^2)$ and $W(z)=U(z^2)$. Then
$P_1-VW$ vanishes to order at least $2r_a$ at both $a$ and $-a$.
Write
\[
 R(z)=\frac1{z+1/3}+\frac1{z+2/3}-\frac1{z+1/4}-\frac1{z+3/4}
     =\frac{B_1(z)}{C_1(z)},
\]
where $C_1$ is the monic product of the four denominators and
$B_1(z)=-5(2z+1)/144$. The notation $B_1,C_1$ for the numerator
and denominator is local to this proof. For $1\le a<m$ put $e_a=2r_{a+1}\le2r_a$.
By evenness the coefficient of $t^{k-1}$ in $W(a+t)$ is
$(-1)^{k-1}\gamma_{a,k}$ for $k\le 2r_a$. Now
\[
 g_k(a+1)-g_k(a)=
 (a+1/3)^{-k}+(a+2/3)^{-k}-(a+1/4)^{-k}-(a+3/4)^{-k}.
\]
The terms involving the target cancel in the difference. Comparing
Taylor coefficients through degree $e_a-1$, we obtain
\[
 W(z+1)-W(z)\equiv R(z)\pmod{(z-a)^{e_a}}.
\]
Both sides change sign under $z\mapsto-1-z$, so the congruence also
holds modulo $(z+a+1)^{e_a}$.

At each of the points $\xi=a,-a-1$, the congruences
$P_1(z+i)\equiv V(z+i)W(z+i)$ for $i=0,1$ hold modulo
$(z-\xi)^{e_a}$. Multiply the second by $V(z)$ and the first by
$V(z+1)$ and subtract. Since $C_1$ is a unit at both points, clearing
the denominator shows that
\[
 C_1(z)\big(P_1(z+1)V(z)-P_1(z)V(z+1)\big)
             -B_1(z)V(z)V(z+1)
\]
vanishes to order at least $e_a$ at $\xi$. No division by $V$ is
needed here. The $2(m-1)$ points are distinct.
Since $r_1=2$, the total multiplicity is at least
$2\sum_{a=1}^{m-1}e_a=4(N-2)$.

Put $d=N-3$. Both $P_1$ and $V$ are even polynomials of degree at
most $2d$. Terms with equal exponents cancel in the alternating product.
For distinct even $i,j\le2d$, the degree of
$(z+1)^iz^j-z^i(z+1)^j$ is at most $i+j-1\le4d-3$.
The displayed polynomial thus has degree at most
$4d+1=4N-11<4(N-2)$ and must vanish identically.

In $\mathbb Q(z)$ this gives $R(z)=(P_1/V)(z+1)-(P_1/V)(z)$.
The residues of a rational first difference sum to zero on each
orbit modulo $\Z$, since translation permutes the orbit and only
finitely many residues contribute. The four simple poles of
$R$ lie on distinct orbits and have nonzero residues. This
contradiction proves the lemma.
\end{proof}

\subsection*{Local divisions and pivots}
Fix a nonzero minor $M$ of order $N-c$, $0\le c\le2$,
independently of $p$. Suppose that, after invertible
row and column operations over $\Z_{(p)}$, we divide
$e$ rows and $e$ columns by $p$, obtaining a
$p$-integral matrix of nullity at least $\nu$
modulo $p$. Then
\begin{equation}\label{minorcost}
 v_p(M)\ge 2e+\nu-3c .
\end{equation}
Indeed, every submatrix of order $N-c$ of the divided
matrix has rank at most $N-\nu$ modulo $p$. Its
determinant therefore has valuation at least $\nu-c$
when nonzero. Restoring the scalings contributes at
least $e-c$ factors of $p$ from the rows and as many
from the columns. By the Cauchy--Binet formula, the
inverse row and column operations express $M$ as a
$\Z_{(p)}$-linear combination of the resulting minors.
This gives \eqref{minorcost}.

Suppose now that $p>\max(23,4m/5)$ and $p\nmid\delta$.
In particular, $4m<5p<p^2$. We work locally, removing the unit
$\delta$ and the unit factors of the diagonal scalings. When $p>m$, use the unpaired nodes of Section~2.
When $p\le m$, put $U=0$. In both cases the original unpaired nodes
$1,\ldots,U$ have
\[
 o=\min(n,U,\lfloor p/4\rfloor),\quad
 d=(\min(n,U,\lfloor p/3\rfloor)-\lfloor p/4\rfloor)_+,\quad
 j=(U-\lfloor p/3\rfloor)_+ .
\]
Here $o,d$ count the ordinary and middle nodes of multiplicity
two, respectively, and $j$ counts all high nodes in this list.
We apply \eqref{change} at the $d$ double middle nodes.
At a simple middle node we leave $pX_{a,1}$ unchanged, since it
is already integral at the shifted point.

Group the other nodes by their squares modulo $p$. A pair $a,p-a$
with $a<p/2$ and no third node has type $(r_a,r_{p-a})$. Call a
pair low, middle or high according as $a<p/4$, $p/4<a<p/3$ or
$a>p/3$. Let $L,P,Q$ be the respective counts of pairs of type
$(2,1)$. The smaller index of such a pair satisfies
\[
 a\ge p-m,\qquad a>m-p,\qquad a\le n<p-a,\qquad a<p/2.
\]
Conversely, these conditions suffice, since $2p-a>m$.
For $p\le m$ every original scaling has $p$-part $p^i$ at order $i$.
If $U=L=0$, integrality alone suffices. Otherwise, for $p\le m$
there is a low mixed pair, so $m-p<n<2p-m$.
Every triple then consists of $a,p-a,p+a$ with
$1\le a\le m-p<p/4$. Since $a\le m-p<n$ and $p-a\ge2p-m>n$,
its type is $(2,1,1)$. The class of zero consists of the node $p$
alone and has $r_p$ indices.

At each low mixed pair we keep $pX_{a,1}$ on both sides.
We subtract the second scaled function from the first and divide
the difference by $p$. In place of the second function we thus obtain
\begin{equation}\label{extra}
 X_{a,1}-pX_{a,2},\qquad X=E,O .
\end{equation}
There are $d+L$ divisions on each side. We include \eqref{extra}
among the unpaired functions. At this node the $g_k(a)$ are
$p$-integral. In the coordinate $w=(z+a)/p$ the singular part of
the new function is $(w^{-1}-w^{-2})/p$, which vanishes at $w=1$.
The contribution at the simple pole of the scaled function at
$p-a$ is therefore integral, since it involves only the value
of the new function there. Conversely, the constant and linear
Taylor coefficients of the scaled simple function at $-a$ lie in
$R$ and $p^{-1}R$, respectively, and the coefficient of the double
pole in \eqref{extra} is divisible by $p$. Here $R=\Z_{(p)}$. For distinct
classes we use the Taylor expansions of Section~4. In particular,
the poles $\pm p$, when present, lie in the zero class modulo $p$,
which contains no pole of a modified function.
Their contributions are integral since $p^kg_k(p)\in R$ by
$4m<p^2$. The original denominator count gives integrality for
entries between unchanged scaled functions. The translation by
$10\beta J_0$ is integral and contributes modulo $p$ only at the
original ordinary double nodes.

Form $X$ and $Y$ from the enlarged lists of unpaired
functions and put $V(z)=X(z)Y(z)\T$. Let $J$ have
the same two off-diagonal entries as before at each
original ordinary double node and zeros elsewhere.
Then \eqref{unpaired} holds with the factor $-2T_p$
replaced by $10(\beta-B_{p-3})$.
Indeed \eqref{reg} requires only that the lower representatives
be less than $p/2$. The new representatives are below $p/4$,
with double coefficient divisible by $p$. There are still $s_p$
evaluations from $S_p$ and two per original high node.

We treat the remaining pivots as in Section~4. The table gives the
determinant and the scalar $v\T D_*^{-1}v$ for each local block,
with $D_*$ as in \eqref{local}.
\[
\begin{array}{c|ccc}
 &\text{low}&\text{middle}&\text{high}\\ \hline
(1,1)&(-25/36,0)&(-385/4,-72/77)&(-49,0)\\
(2,1)&\text{use }(1,1)&(100,-1)&(-665,5/133)\\
(2,1,1)&(625/324,0)&-&-
\end{array}
\]
For type $(2,2)$ use \eqref{local}. The numerators and denominators
of all the displayed block determinants have no prime factors
outside $\{2,3,5,7,11,19,23\}$, so these pivots are units.
For pairs the matrices are principal submatrices of the
four-dimensional blocks. For the triple,
use $w^{-1},w^{-2},(w-1)^{-1},(w+1)^{-1}$. The moments at $0$ vanish,
those at $1$ are the low pair moments $v'_i$ of Section~5, and those
at $-1$ are $(-1)^{i+1}v'_i$. Indeed, since $p+a<5p/4$, the only new multipliers
in the two sums would be $3$ and $4$, respectively. The coprimality
conditions exclude both. Thus the triple has matrix and vector
\[
 \begin{pmatrix}
 0&0&-5/6&5/6\\
 0&0&-5/6&-5/6\\
 -5/6&-5/6&235/36&0\\
 5/6&-5/6&0&-235/36
 \end{pmatrix},\qquad (0,0,-5/6,-5/6)\T .
\]
We apply the functional to a product by summing its principal
parts with these moments. For example, the entry for the two
simple poles at $1,-1$ is zero since their first moments coincide.
The three poles are distinct modulo $p$ in the coordinate $w$.
As for pairs, the regular terms have coefficients in $pR$ and
the couplings to functions in other classes use their values at $-a$.
The ancillary file \texttt{mixed.py} checks the table by partial
fractions.

The function \eqref{extra} has a pole at $-a$, so the evaluation
formula for distinct classes does not apply to its own pivot.
However, the first pivot coordinate $pX_{a,1}$ pairs to zero
modulo $p$ with every function on the enlarged unpaired list,
including \eqref{extra}, since $g_k(a)$ is integral and no two
distinct nodes on that list are congruent up to sign modulo the prime. The $(2,2)$ entry of the inverse of the low
$(1,1)$ pivot is zero. Its Schur correction therefore vanishes.

For a middle pair of type $(2,1)$, the evaluation $V(a)$ is present
in the first sum of \eqref{unpaired}. Since $V(-a)=-V(a)$, its
coefficient after elimination is $1+(-1)=0$. Each high pair of
type $(2,1)$ adds at most one evaluation. All other pairs either
leave the coefficient unchanged or modify an existing term, and
the triples give no correction.

For $p\le m$ it remains to consider the case $L>0$.
Then $n<2p-m\le p$, so the node $p$ has only one index.
We claim that its row vanishes modulo $p$ off the diagonal.
The corresponding even function is
\[
 pE_{p,1}(z)=-\frac{2p^2}{z^2-p^2}.
\]
Let $G$ be any transformed odd function at a node $b\ne p$.
Since $m<5p/4$, we have $p\nmid b$. At $-b$ the Taylor coefficients
of $pE_{p,1}$ lie in $p^2R$. The coefficients of the principal part of $G$
lie in $R$, and the coefficient of order two belongs to $pR$
even in \eqref{extra}.
Thus the coefficients of orders one and two in the product at
$-b$ lie in $p^2R$ and $p^3R$, respectively. Their contributions
vanish modulo $p$ since $p^kg_k(b)\in R$. At $-p$ the only
possible principal term has coefficient $pG(-p)\in p^2R$, since
$G$ has unit denominators there and $G(-p)\equiv G(0)=0\pmod p$.
Its contribution also vanishes, as $pg_1(p)\in R$.
The translation has no entry between distinct nodes.

Thus for $p\le m$ we may omit the node $p$ when bounding the
nullity from below. Restoring its row and column increases the
rank by at most one, since the row is supported on that column.
For $p>m$ we omit no node.
The Schur complement of the pivots has size $U+\min(n,U)+L$
and rank at most
\[
 s_p-P+Q+2j+2o\,\ind_{p\in\N_\beta}.
\]
Since the pivots are invertible, the nullity of the full reduced
matrix is at least that of this complement. Put
$Z=U+\min(n,U)+L-s_p+P-Q-2j$. By \eqref{minorcost},
\begin{equation}\label{mixval}
 v_p(M)\ge 2(d+L)+(Z-2o\,\ind_{p\in\N_\beta})_+-6 .
\end{equation}
The loss of at most $3c\le6$ comes solely from passing to a minor.
When $U=L=0$ we have $P\le s_p$, so integrality alone suffices.
For $h=1$, $\beta=0$ and $p>m$, taking the full determinant
when it is nonzero gives \eqref{valuation} without loss.
For $p\le4m/5$ we use only $v_p(M)\ge0$.

\section{Combining the determinant estimates}\label{sec:more}
For real $x\ge0$ put
\[
 u=\min((x-1)_+,1),\quad v=\min(u,h),\quad j_0=(u-x/3)_+ ,
\]
\[
 d_0=(\min(v,x/3)-x/4)_+,\qquad o_0=\min(v,x/4).
\]
Denote by $L_0,P_0,Q_0$ the lengths of the intersections of
\[
 (|x-1|,\min(h,x-h,x/2))
\]
with $(0,x/4),(x/4,x/3),(x/3,x/2)$, respectively. We assign length
zero to an empty interval. Put
\begin{align*}
 z&=u+v+L_0-x/12+P_0-Q_0-2j_0,\\
 F_h(x)&=2(d_0+L_0)+z_+,\qquad
 G_h(x)=2(d_0+L_0)+(z-2o_0)_+ .
\end{align*}
At $x=p/m$, these functions give the two lower
bounds in \eqref{mixval} divided by $m$, up to
$O(1/m)$, as follows by counting integers in the
indicated intervals.
For $x\le4/5$ we have $L_0=0$ and $P_0\le x/12$, so both
functions vanish. They also vanish for $x\ge a_h=12(1+h)$. Set
\[
 A_h=\int_0^{24} F_h,\quad B_h=\int_0^{24} G_h,\quad
 k_h(t)=\frac{2(F_h(a_ht)-G_h(a_ht))}{1+h},\quad
 R_h=\frac{H_h-B_h}{6(1+h)^2}.
\]
Each kernel is nonnegative and piecewise linear. Its support is
contained in $[1/24,1]$, since $F_h-G_h=\min(z_+,2o_0)$ vanishes
for $x\le1$.
\begin{proposition}\label{family}
For fixed $h\in[1/3,1]$ and $\beta\in\mathbb Q$,
\begin{equation}\label{mbudget}
 \frac1y\sum_{p\notin\N_\beta} k_h(p/y)\log p\le R_h+o(1).
\end{equation}
The estimate also holds along any sequence $y\to\infty$ with
a varying target $\beta=\beta(y)$ satisfying $\log H(\beta)=o(y)$.
\end{proposition}
\begin{proof}
Let $m$ be an integer nearest to $y/a_h$. By Lemma~\ref{minor}
we may choose a nonzero minor of codimension at most two.
The term involving the height of the target in \eqref{mh} is $o(m^2)$.
Since both functions are bounded, the primes dividing
$\delta$ contribute at most
$O(m\log\delta)=o(m^2)$ to the sum of the proposed
lower bounds weighted by $\log p$.
By the prime number theorem,
\[
 \sum_p G_h(p/m)\log p=(B_h+o(1))m.
\]
Summing \eqref{mixval} with weight $\log p$ and using
$\sum_p v_p(M)\log p=\log|M|$ together with
\eqref{mh}, we obtain
\[
 m\sum_{p\notin\N_\beta}(F_h-G_h)(p/m)\log p
 \le (H_h-B_h+o(1))m^2.
\]
For each prime the loss in \eqref{mixval} and the rounding
errors in the counts are bounded by an absolute constant.
Their total contribution is $O(\sum_{p\le24m}\log p)=O(m)$.
Dividing by $6(1+h)^2m^2$ gives \eqref{mbudget}
at the scale $a_hm$, with the target $\beta=\beta(y)$
held fixed. Since $|a_hm-y|=O(1)$, replacing $a_hm$
by $y$ changes the left-hand side by $O(1/y)$,
by the Lipschitz continuity of $k_h$ and the estimate
$\sum_{p\le2y}\log p=O(y)$.
\end{proof}

\subsection*{The case of two orders at every node}
For $h=1$ the three lengths $L_0,P_0,Q_0$ vanish. Writing $k=k_1$,
we obtain
\[
 k(t)=\max(0,\min(46t-2,12t,2-2t)),\qquad
 I=\int_0^1 k(t)\,\dd t=\frac{2304}{2737}.
\]
The knots are $1/23,1/17,1/7,1$. The integrals of $F_1,G_1$
are $1475/69,419/357$, respectively. Hence $R_1=2111/4284$ and
$C:=I-R_1=289/828$. These values also follow from the integration
rule in the next section.

\section{Weighted densities}\label{sec:scales}
We call a set $\A$ of primes admissible if \eqref{mbudget} holds
with this set in place of $\N_\beta$ for each fixed $h\in[1/3,1]$.
Write $\A^c$ for its complement among the primes. Subtracting the
sum over the complement from the sum over all primes and applying
the prime number theorem, we obtain
\[
 \frac1y\sum_{p\in\A} k_h(p/y)\log p\ge I_h-R_h+o(1),
 \qquad I_h=\int_0^1 k_h(t)\,\dd t .
\]
We integrate with respect to $\dd y/y$ from $1$ to $X$.
The substitution $t=p/y$ and the nonnegativity of the kernel give
\[
 (I_h-R_h+o(1))\log X\le
 \sum_{\substack{p\le X\\p\in\A}}\frac{\log p}{p}
 \int_{p/X}^1 k_h(t)\,\dd t
 \le I_h\sum_{\substack{p\le X\\p\in\A}}\frac{\log p}{p}.
\]
Put $A(X)=\sum_{p\le X,\,p\in\A}(\log p)/p$.
The corresponding sum over all primes is asymptotic to $\log X$.
Since $I_h=(A_h-B_h)/(6(1+h)^2)>0$, as verified in the
proof of Lemma~\ref{besth}, we have
$A(X)\ge(1-R_h/I_h+o(1))\log X$.
Partial summation gives
\[
 \sum_{\substack{p\le X\\p\in\A}}\frac1p
 =\frac{A(X)}{\log X}+\int_2^X\frac{A(t)}{t\log^2 t}\,\dd t.
\]
Since $\sum_{p\le X}1/p\sim\log\log X$, both lower relative densities
are at least
\[
 q_h=1-\frac{R_h}{\int_0^1 k_h(t)\,\dd t}
     =\frac{A_h-H_h}{A_h-B_h}.
\]
To determine the maximum, let $h_*$ be the positive root of
\[
 9698106h^2+908578h-7544193=0.
\]
Then $0.8363885138111388<h_*<0.8363885138111389$ and
\begin{equation}\label{qstar}
 q_*:=q_{h_*}
 =\frac{1547(-143h_*^2+795h_*-74)}
 {69(9790h_*^2+13392h_*+8243)}=0.41859828281402\ldots .
\end{equation}

\begin{lemma}\label{besth}
The function $q_h$ on $[1/3,1]$ has its unique maximum at $h_*$.
\end{lemma}
\begin{proof}
For fixed $h$, subdivide $[0,24]$ at the abscissae of the isolated
intersections of the graphs of
\begin{equation}\label{affines}
 0,\quad1,\quad h,\quad x-h,\quad x-1,\quad 1-x,\quad x/2,\quad x/3,\quad x/4 .
\end{equation}
On each subinterval insert the interior zeros of $z$ and $z-2o_0$,
omitting any function that vanishes identically there. The trapezoidal
rule is then exact.

To see how the integrals depend on $h$, regard the abscissae of the
intersections as affine functions of $h$ and include the endpoints
$0,24$. Subdivide the parameter interval wherever two of these
functions cross or two parallel lines in \eqref{affines} coincide.
The order of the abscissae is fixed in each strip. Subdivide further
wherever $z$ or $z-2o_0$ changes sign at an endpoint of an
$x$-interval. The values at these endpoints are affine in $h$.
The inserted zeros, when present, are also affine in $h$ on each
resulting subinterval, since the coefficient of $x$ is constant.
Hence the integrals are piecewise quadratic in $h$.

The subdivision has $25$ endpoints, including $1/3$ and $1$.
On each subinterval we interpolate $U=A_h-H_h$ and $V=A_h-B_h$
at the two endpoints and the midpoint. Merging adjacent subintervals
on which both polynomials agree leaves the endpoints
\[
 1/3,\quad 6/13,\quad 8/15,\quad 6/11,\quad 3/5,\quad
 5/6,\quad 6/7,\quad 11/12,\quad 1 .
\]
We have $V>0$ on each subinterval. The quadratic $U'V-UV'$ is
positive on the first five subintervals and negative on the last two. On $[5/6,6/7]$,
\[
 U=(-143h^2+795h-74)/69,\qquad
 V=(9790h^2+13392h+8243)/1547 .
\]
Here $106743(U'V-UV')$ is the negative of the polynomial
defining $h_*$. Since $V>0$ and $U/V$ is continuous at the
subdivision points, these signs show that $q_h$ is strictly
increasing on $[1/3,h_*]$ and strictly decreasing on $[h_*,1]$. For each sign test it suffices to check the endpoints and any
interior vertex, as in \texttt{weighted.py}. The bounds on $h_*$
follow by substitution. To verify \eqref{qstar}, evaluate $U/V$ at
the lower endpoint of this enclosure and check that
$U-0.41859828281403V$ is negative on $[5/6,6/7]$.
\end{proof}

\begin{theorem}\label{optlog}
For admissible sets the best lower bound for either lower weighted
density and for the upper natural density is $q_*$. One set attains
all three bounds simultaneously.
\end{theorem}
\begin{proof}
The two weighted bounds follow from Lemma~\ref{besth}. Put
$\vartheta_{\A}(X)=\sum_{p\le X,\,p\in\A}\log p$. For any set of
primes, $\vartheta_{\A}(X)/X$ differs from the proportion of primes
in the set up to the cutoff by $o(1)$. This follows from the prime
number theorem and the estimate $\sum_{p\le X}\log(X/p)=\int_2^X\pi(t)\,\dd t/t=O(X/\log X)$.
If $D$ denotes the upper natural density, partial summation gives
\[
 A(X)=\frac{\vartheta_{\A}(X)}X+
 \int_2^X\frac{\vartheta_{\A}(t)}{t^2}\,\dd t
 \le (D+o(1))\log X .
\]
Thus $D\ge q_*$ for every admissible set.

To show that the bounds are attained, select the $j$th prime exactly when $\lfloor jq_*\rfloor-\lfloor(j-1)q_*\rfloor=1$.
The resulting set has counting function $\lfloor q_*\pi(X)\rfloor$.
The counting function of the complement differs from
$(1-q_*)\pi(X)$ by less than one. For fixed $h$, the function
$t\mapsto k_h(t/y)\log t$ has total variation $O_h(\log y)$
on $[2,y]$. By partial summation, the left-hand side of
\eqref{mbudget} for the selected set is therefore
\[
 \frac{1-q_*}{y}\sum_{p\le y}k_h(p/y)\log p
 +O_h\left(\frac{\log y}{y}\right).
\]
By the prime number theorem this tends to
$(1-q_*)I_h\le (1-q_h)I_h=R_h$, so the selected set is admissible.
The same partial summations as above give both weighted densities
equal to $q_*$.
\end{proof}

\section{Lower natural density}\label{sec:natural}
For an admissible set write $d_-(\A)=\liminf_{X\to\infty}
\#\{p\le X:p\in\A\}/\pi(X)$. For any finite list of triples
$(h_i,r_i,a_i)$ with $1/3\le h_i\le1$ and $r_i,a_i>0$, put
$H(t)=\sum_i a_i k_{h_i}(t/r_i)$. We apply \eqref{mbudget} with
$y=r_iX$ and $h=h_i$, multiply by $a_ir_i$ and sum. This gives
\[
 \frac1X\sum_{p\le X}\min(1,H(p/X))\log p
 \le\frac{\vartheta_{\A}(X)}{X}+\frac1X\sum_{p\in\A^c}H(p/X)\log p
 \le\frac{\vartheta_{\A}(X)}{X}+\sum_i a_ir_iR_{h_i}+o(1).
\]
The prime number theorem gives
\begin{equation}\label{mdual}
 d_-(\A)\ge\mathcal D(H):=\int_0^1\min(1,H(t))\,\dd t-
     \sum_i a_ir_iR_{h_i}.
\end{equation}
Here $\mathcal D$ depends on the chosen list. The sum over $\A^c$
may include primes greater than $X$ when $r_i>1$. In particular, if $h=1$
and $H(t)=ak(t/r)$, then
\begin{equation}\label{tail}
 \mathcal D(H)=Car-\int_0^1(H(t)-1)_+\,\dd t-\int_1^\infty H(t)\,\dd t.
\end{equation}

\subsection*{One scale suffices for one quarter}
Take $r=6/5$ and $a=3/4$. In the variable $u=t/r$, the graph of
$ak(u)$ crosses the line of height one at $1/9$ and $1/3$.
The region between the graph and the line on this interval is
a triangle with apex at $1/7$ and height $2/7$.
On $5/6\le u\le1$ we have $k(u)=2-2u$. Thus \eqref{tail} gives
\[
 d_-(\N)\ge \frac9{10}C
 -\frac65\cdot\frac12\left(\frac13-\frac19\right)\frac27
 -\frac9{10}\left(1-\frac56\right)^2
 =\frac{485}{1932}>\frac14 .
\]

\subsection*{The optimum over all parameters and scales}
For $h\in[1/3,1]$ and $r>0$ write $k_{h,r}(t)=k_h(t/r)$.
Let $\mathcal F$ consist of the measurable $f\colon[0,1]\to[0,1]$ satisfying
\begin{equation}\label{feas}
 \int_0^1 f(t)k_{h,r}(t)\,\dd t\le R_hr
 \qquad (1/3\le h\le1,\ r>0).
\end{equation}
Here $f$ represents the proportion of primes in the complement
on a rescaled interval.

\begin{theorem}\label{optimal}
Let $\Dopt$ be the supremum of $\mathcal D(H)$ in \eqref{mdual} over all
finite lists as above. Then
\begin{equation}\label{opteq}
 \Dopt=1-\max_{f\in\mathcal F}\int_0^1 f(t)\,\dd t
      =\min_{\A\ \mathrm{admissible}} d_-(\A).
\end{equation}
No finite list attains the supremum. Moreover,
\[
 0.29463231207<\Dopt<0.29463231229 .
\]
\end{theorem}

\begin{proof}
\emph{Equality of the two optimization problems.}
Write $M_0=\sup_{f\in\mathcal F}\int_0^1 f$.
The pointwise inequality $\min(1,H)\le1-f+fH$ and \eqref{feas}
give $\mathcal D(H)\le1-M_0$.

For the reverse inequality, consider the primitives
$P(x)=\int_0^x f(t)\,\dd t$ of all measurable functions $0\le f\le1$.
By absolute continuity these are precisely the nondecreasing
$1$-Lipschitz functions vanishing at zero. They form a convex set,
compact in the uniform norm by the Arzelà--Ascoli theorem. For fixed $h,r$,
the functional $P\mapsto\int_0^1 k_{h,r}\,\dd P$ is continuous by
integration by parts, since $k_{h,r}$ has bounded variation.
Thus the maximum defining $M_0$ exists.

Choose $0<\epsilon<1-M_0$. This is possible by the one-scale
bound and $\Dopt\le1-M_0$. No primitive satisfies both \eqref{feas}
and $P(1)\ge M_0+\epsilon$. Since these conditions are closed,
compactness gives a finite list $(h_1,r_1),\ldots,(h_n,r_n)$
for which the same holds. Thus the compact convex set of vectors
\[
 \left(\int_0^1 f k_{h_1,r_1},\ldots,\int_0^1 f k_{h_n,r_n},\int_0^1 f\right),
 \qquad 0\le f\le1,
\]
is disjoint from the closed convex set
$\{(z_1,\ldots,z_n,w): z_i\le R_{h_i}r_i,\ w\ge M_0+\epsilon\}$.
By strict separation there is a linear functional $bw-\sum_i a_i z_i$
whose supremum on the first set is less than its infimum on the
second. Necessarily $a_i,b\ge0$ by the unbounded directions of the
second set. Also $b>0$. Indeed, if $b=0$, the functional vanishes
both at the origin of the first set and at
$(0,\ldots,0,M_0+\epsilon)$ in the second set,
contrary to strict separation. Normalize $b=1$ and discard zero weights.
We obtain
\[
 \int_0^1(1-H)_+
 =\sup_{0\le f\le1}\int_0^1 f(1-H)
 <M_0+\epsilon-\sum_i a_i r_i R_{h_i} .
\]
Here the supremum is attained by the indicator of $\{H<1\}$.
It follows that $\Dopt\ge1-M_0-\epsilon$, as required.

\medskip
\noindent\emph{Realization by primes.}
Inequality \eqref{mdual} gives $d_-(\A)\ge\Dopt$ for every admissible
set. To construct a set attaining equality, take a maximizing $f$ and put
$f_n=f\ind_{[1/n,1]}$ for $n\ge2$. We choose numbers $X_n$
with $X_n/n>24X_{n-1}$ for $n>2$, and sets
$\mathcal B_n$ of primes in $(X_n/n,X_n]$ satisfying
\begin{equation}\label{approx}
 \sup_{0\le t\le1}
 \left|\frac{\vartheta_{\mathcal B_n}(tX_n)}{X_n}
        -\int_0^t f_n(u)\,\dd u\right|\le n^{-2}.
\end{equation}
For fixed $n$, partition $[1/n,1]$ into finitely many intervals of
length less than $1/(2n^2)$. On each interval replace $f_n$ by its
average $\rho$. The error in the primitive is less than $1/(2n^2)$,
since the integrals agree on every complete subinterval.
Number the primes in each corresponding interval starting at one
and take the $j$th prime when $\lfloor j\rho\rfloor-\lfloor(j-1)\rho\rfloor=1$.
On each initial segment the number selected differs by at most one
from $\rho$ times the number of primes in the segment. By partial
summation the error in the sum of logarithms is $O(\log X_n)$ per
interval. Write $\vartheta(x)=\sum_{p\le x}\log p$. By the prime number
theorem, monotonicity and a finite partition,
$\sup_{0\le t\le1}|\vartheta(tX_n)/X_n-t|=o(1)$.
Thus \eqref{approx} holds once $X_n$ is sufficiently large for this
fixed partition.

Put $\A^c=\bigcup_{n\ge2}\mathcal B_n$. The support of
$k_h(p/y)$ lies in $[y/24,y]$. By the choice of the cutoffs,
this interval meets at most one of the intervals $(X_n/n,X_n]$.
If it meets the $n$th, put $r=y/X_n\ge1/n$. By partial summation
and \eqref{approx},
\[
 \frac1y\sum_{p\in\A^c}k_h(p/y)\log p
 =\frac1r\int_0^1 f_n(t)k_{h,r}(t)\,\dd t+O(1/(rn^2))
 \le R_h+O(1/n).
\]
The error is uniform in the scale, since $\|k_{h,r}\|_\infty$ and
the total variation of $k_{h,r}$ are bounded independently of $r$.
As $y\to\infty$, the index of any interval met satisfies $n\to\infty$.
Hence $\A$ is admissible.
At $X_n$ the contribution of previous intervals is
$O(X_{n-1}/X_n)=o(1)$ after normalization, and
$\int_0^1 f_n\to M_0$. Thus $\vartheta_{\A^c}(X_n)/X_n\to M_0$, whence
$d_-(\A)\le1-M_0$. The reverse inequality follows
from \eqref{mdual} and $\Dopt=1-M_0$.
Hence $d_-(\A)=1-M_0$.

\medskip
\noindent\emph{Nonattainment by finite families.}
Every finite sum $H$ vanishes on some interval $[0,\eta]$ with
$0<\eta<1$. Adding a term with $h=1$, scale $0<r<\eta$ and weight $1/2$ increases
$\mathcal D(H)$ by $(I-R_1)r/2=Cr/2>0$, since $k/2<1$.

\medskip
\noindent\emph{Lower certificate.}
We use numerical search only to choose the rational data.
The $11$ triples in \texttt{mixtures.txt} already give
$\mathcal D(H)>0.29459074$ by the integration rule below.
The $69$ rows $(i,j,k)$ in \texttt{family.txt} give the triples
$(i/10^{16},j/10^{17},k/10^{14})$ in \eqref{mdual}. To integrate the sum $H$ clipped at one, subdivide
$[0,1]$ at the knots of all the summands. On each subinterval
write the endpoint values in increasing order as $u\le v$.
The mean of
$\min(1,H)$ is $(u+v)/2$ if $v\le1$, is $1$ if $u\ge1$, and is
$1-(1-u)^2/(2(v-u))$ otherwise. The resulting value of
$\mathcal D(H)$ lies between $0.29463231207452$ and $0.29463231207453$.

\medskip
\noindent\emph{Upper certificate.}
The $120$ rows $(i,j,k)$ of \texttt{complement.txt} give a function
$f$ equal to $k/10^{14}$ on each disjoint interval
$[i/10^{17},j/10^{17})$ and zero elsewhere. Direct summation gives
\[
 0.29463231228496<1-\int_0^1 f(t)\,\dd t<0.29463231228497 .
\]
It remains to check \eqref{feas} for all $h,r$.

Use the original subdivision into $24$ intervals in
Lemma~\ref{besth}, before merging adjacent intervals.
On each such interval the knots of
$(1+h)k_h(x/(1+h))$ are affine in $h$, their order
is fixed in the interior, and the slopes are constant. Indeed, this function equals $2(F_h(12x)-G_h(12x))$.
Write it as
\[
 \sum_j c_j(x-a_j-b_jh)_+,
\]
where $c_j$ is the change in slope at $a_j+b_jh$.
The ordered knots at the two trisection points determine these
affine functions. By continuity the formula also holds at the endpoints,
where knots may coincide. Put $P(h)=6(1+h)^2R_h=H_h-B_h$,
a quadratic on each interval. Merging adjacent intervals with
identical $P$ and identical lists of $(a_j,b_j,c_j)$ up to permutation
leaves the eight intervals of Lemma~\ref{besth}.

Let $e_t=f(t-)-f(t+)$ at the endpoints of the steps, extending $f$
by zero. Put $s=(1+h)/r$. Integrating each summand over the steps
and multiplying \eqref{feas} by $6(1+h)^2/r$ gives the equivalent condition
\begin{equation}\label{cert}
 3\sum_{t,j}e_t c_j(st-a_j-b_jh)_+^2-P(h)\le0 .
\end{equation}
For $s\le2^{-4}$ or $s\ge2^{33}$ the integral in \eqref{feas}
vanishes, since the scaled kernel in $x$ is supported on
$[1/12,1+h]$ and $f$ vanishes below $3\cdot10^{-10}$.
Checking the endpoints of each interval and any interior minimum
gives $P(h)>4$.

Pair each of the eight intervals with each range $2^n\le s\le2^{n+1}$,
$-4\le n<33$. On each resulting rectangle we bound the left-hand
side of \eqref{cert} from above.
For a term $wL_+^2$ with $L$ affine, use $wL^2$ if $L\ge0$
throughout, and zero if $L\le0$ throughout. Otherwise use
$\max(w,0)L^2$. It suffices to test the signs at the corners.
We obtain a quadratic majorant $Q(s,h)$ with coefficients $A,B$ of $s^2,h^2$.
On a rectangle of side lengths $u,v$ in the two variables,
\[
 Q\le \max_{\rm corners}Q+
           \tfrac14\big((-A)_+u^2+(-B)_+v^2\big).
\]
Indeed, bilinear interpolation reproduces $1,s,h,sh$ exactly.
For the square of either variable the interpolation error is at most
one quarter of the square of the corresponding side length.
If the bound is negative, discard the rectangle. Otherwise bisect
both sides and repeat on the four smaller rectangles.

The files \texttt{hinges.py} and \texttt{enclosure.py} implement
these rational operations. The test discards all rectangles after
$59\,752$ visits, including the parent rectangles. The maximum
depth is $20$.
This verifies \eqref{feas} and completes the proof.
\end{proof}

As a separate check, \texttt{triangles.py} verifies \eqref{cert}
using quadratic Bernstein coefficients on triangles. It uses the
same rational profile and visits $111\,644$ triangles, counting parents.

Proposition~\ref{family} and Theorems~\ref{optlog} and~\ref{optimal}
give Theorem~\ref{main} by taking $\beta=0$. The same density bounds hold
for every fixed rational target. Both optimality assertions concern
what follows from \eqref{mbudget} alone. In particular, they give no
upper bound for the actual density of non-Wolstenholme primes.

\subsection*{Comparison with a single kernel}
For $h=1$ alone, the proof of \eqref{opteq} applies with this
restriction throughout. The optimum then lies between $0.2832782165$
and $0.283278219$. The $43$ pairs $(i,j)$ in
\texttt{scales.txt} specify $(r,a)=(i/10^{15},j/10^{12})$.
The $118$ rows $(i,j,k)$ in \texttt{profile.txt} specify height
$k/10^{13}$ on $[i/10^{15},j/10^{15})$ and zero elsewhere.
The same integration rule gives the lower bound. For the upper
bound we use the primitive of $k$ given by
\[
 23(t-1/23)_+^2-17(t-1/17)_+^2-7(t-1/7)_+^2+(t-1)_+^2 .
\]
Thus $r^{-1}\int_0^1 f(t)k(t/r)\,\dd t$ is piecewise quadratic in
$1/r$. Checking its $768$ knots and any interior maxima gives a
value below $R_1$ on every piece, as verified in \texttt{optimal.py}.
The corresponding optimal weighted constant is $C/I=34391/82944$
by the rounding argument of Theorem~\ref{optlog}.

\subsection*{The best single scale}
For $h=1$ and a single scale, the maximizing scale and weight
are unique.
\begin{proposition}\label{unique}
Put $b=6/7-C$ and $v=\sqrt{42b^2+6b}-7b$. The unique maximizer
of $\mathcal D(ak_{1,r})$ over $r,a>0$ is
\[
 r=\frac1{1-v},\qquad a=\frac1{2(b+v)} .
\]
The corresponding bound is $0.2511758293\ldots$.
\end{proposition}
\begin{proof}
We first show that a positive maximum exists. We have
$\mathcal D(ak_{1,r})\le Cra$ and $\mathcal D(ak_{1,r})\le1-R_1ra$.
For $r\le1$ the objective is $r$ times its value at scale one
with the same weight. For $r\ge4$ it
is nonpositive, since $\int_0^1 k(t/r)\,\dd t\le6/r<R_1r$.
Together with the positive example in Section~\ref{sec:natural},
these estimates restrict the search to a compact rectangle with
$1\le r\le4$. For fixed $a$, the support of $(ak-1)_+$ is contained
in $[0,1-\delta]$ for some $\delta>0$, since $k(1)=0$.
Hence, for $r>1$ sufficiently close to one, the first
integral in \eqref{tail} is $r$ times its value at
$r=1$. The second integral is $O_a((r-1)^2)$.
Thus the right derivative at $r=1$ equals the value
of the objective there.
Since the maximum is positive, a maximizer has $1<r<4$.

For fixed $r$, the objective is linear in $a$ up to $a=7/12$,
and its derivative is continuous for $a>0$ since the positive level
sets of $k$ have measure zero. A positive maximum must have $a>7/12$.
For $a\ge17/12$ the derivative is at most
\[
 r\left(\int_{\{0\le u\le1:\,k(u)\le12/17\}} k(u)\,\dd u-R_1\right)<0,
\]
since the integral is at most
$\int_0^{1/7}12u\,\dd u+\int_{11/17}^1(2-2u)\,\dd u<R_1$.
Finally, if $ak(1/r)\ge1$, the derivative with respect to $r$
is negative. Indeed, $1/r>1/7$, so the integrand equals one
on the decreasing branch up to $1/r$. On the increasing branches the integrand
$\min(1,ak(t/r))$ is nonincreasing in $r$ and the cost has derivative
$R_1a>0$. Differentiation under the integral is justified by the
Lipschitz bound and the finitely many breakpoints.

At the maximum the excess therefore forms a complete triangle with
slopes $12a$ and $-2a$ in the variable $t/r$. Its area in that
variable is $7a(12/7-1/a)^2/24$. Setting $v=1-1/r$ in \eqref{tail}
gives
\[
 \mathcal D(ak_{1,r})=\frac{1-a(b+v^2)-7/(24a)}{1-v}.
\]
Setting the partial derivatives with respect to $a$ and $v$
equal to zero and substituting the first equation into the second,
we obtain
$7/(24a^2)=b+v^2$ and $1/a=2(b+v)$. Hence
$v^2+14bv+7b^2-6b=0$. Since $0<b<6/7$, this equation has just
one positive root, which proves the assertion.
\end{proof}

\enlargethispage{\baselineskip}
\section{Primes in multiplicative intervals}\label{sec:intervals}
For a set $\A$ of primes, write
\[
 D_a(\A)=\liminf_{X\to\infty}
 \frac{\#\{aX<p\le X:p\in\A\}}{\pi(X)-\pi(aX)} .
\]
\begin{theorem}\label{interval}
Suppose that \eqref{mbudget} holds with $\A$ in place of $\N_\beta$.
If $h=1$, then
\[
 D_a(\A)\ge\frac{(b_1-a)_+}{1-a},\qquad
 b_1=\frac{2173}{6395},\qquad 1/6\le a<1 .
\]
If $h=2/5$, then
\[
 D_a(\A)\ge\frac{(b_2-a)_+}{1-a},\qquad
 b_2=\frac74\left(1-\sqrt{\frac{15097037}{23963940}}\right)
 >0.360991,\qquad 1/4\le a<1.
\]
Each bound is sharp for its respective single inequality.
\end{theorem}
\begin{proof}
Write $k',R'$ for the kernel and the corresponding constant
in either case. Suppose that $a<b$ and that we can choose
$s,\lambda>0$ so that $w(u)=k'(su)$ satisfies
\[
 w\ge\lambda\ \text{on }[a,b],\qquad w\le\lambda\ \text{on }[b,1],
 \qquad \int_b^1w(u)\,\dd u=R'/s.
\]
For $\mathcal B=\A^c$ and $aX<p\le X$ we have
\[
 \lambda\ind_{\mathcal B}(p)\le w(p/X)\ind_{\mathcal B}(p)
       +(\lambda-w(p/X))\ind_{p>bX}.
\]
Sum with weight $\log p$ and divide by $X$.
Since the kernel is nonnegative, we may extend the
first sum on the right to all primes in $\mathcal B$.
Applying \eqref{mbudget} at $y=X/s$ bounds its
contribution by $R'/s+o(1)$. The prime number theorem
applied to the remaining sum gives
\[
 \lambda\frac{\vartheta_{\mathcal B}(X)-\vartheta_{\mathcal B}(aX)}{X}
 \le R'/s+\lambda(1-b)-\int_b^1w(u)\,\dd u+o(1)=\lambda(1-b)+o(1).
\]
The total logarithmic weight of the interval is
$(1-a+o(1))X$. Subtracting the contribution of
$\mathcal B$ and using $\log p=\log X+O_a(1)$
throughout the interval gives the asserted bound.
For $a\ge b$ the lower bound is immediate.

For $b=b_1=(1-R_1)/(1+R_1)$, take $s=1/(1+b)$ and $\lambda=2s$.
The lower bound on the first interval follows from $12a\ge2$, $46a-2/s\ge2$ and
$2/s-2b=2$. On $[b,1]$ the function $w(u)=2-2su$ decreases from
the prescribed level and has integral $1-b=R_1/s$.

For $h=2/5$, the integration rule in the proof of
Lemma~\ref{besth} gives $R'=10695497/23963940$.
For all $t\ge0$ we have
\[
 k_h(t)\le V(t):=\min(8/7,(2-2t)_+),
 \qquad k_h(t)=V(t)\quad(t\ge 5/28).
\]
Indeed, $F_h-G_h=\min(z_+,2o_0)$ and $z\le1+h-x/12$.
To see the latter inequality, note that for $x<2$ we have
$u+L_0+P_0\le x/2$, whereas for $x\ge2$ there are no pairs.
In both cases $v\le h$. Equality with the majorant follows since
for $x\ge3$ we have $u=1$, $v=o_0=h$ and $L_0=P_0=Q_0=j_0=0$.
Take $s=\sqrt{R'+(3/7)^2}$, $b=b_2$ and $\lambda=8/7$.
Then $s/4>5/28$, $bs<3/7<s$ and $\lambda b=2(1-s)$.
Consequently
\[
 \int_{bs}^s k_h(t)\,\dd t
 =1-(3/7)^2-(1-s)^2-\lambda bs=s^2-(3/7)^2=R'.
\]
Thus all three conditions hold.

To prove sharpness in each case, take $X_n=100^n$ and let
$\mathcal B$ consist of the primes in the union of the intervals
$(bX_n,X_n]$. Since each kernel is supported in $[1/24,1]$
and $100b>24$, at most one interval contributes at any scale.
For the contributing interval, put $v=X_n/y$.
By partial summation the normalized sum is
$\int_{bv}^v k'(t)\,\dd t+o(1)$ uniformly in the endpoints.
This follows from the bounded variation of the kernel and the
uniform convergence of $\vartheta(ty)/y$ to $t$ on $[0,1]$.

In the first case the integral is bounded by
$(1-bv)_+^2-(1-v)_+^2$. For $0\le v\le1$ this equals
\[
 R_1-(1-b^2)(v-s)^2,
\]
and for $v\ge1$ it is nonincreasing.
Hence its maximum is $R_1$, attained at $v=s$. In the second case we use the upper bound $\int_{bv}^v V$.
Its derivative $V(v)-bV(bv)$ is positive up to $3/7$ and
equals $2-2v-b\lambda$ from there to $1$, since $b<3/7$.
Thereafter it is nonpositive. Thus the maximum is attained at
$s$ and equals $R'$. Each construction therefore satisfies
the corresponding inequality. Since $X_{n-1}=X_n/100<aX_n$, none of the preceding
blocks meets $(aX_n,X_n]$. For $a<b$ the primes of
$\A$ in this interval are precisely those in
$(aX_n,bX_n]$, and for $a\ge b$ there are none.
By the prime number theorem the proportions at $X_n$
therefore tend to $(b-a)_+/(1-a)$.
Together with the lower bound this proves equality.
\end{proof}

The first bound gives $62/6395$ at $a=1/3$. Tuma \cite[Theorem~7]{T}
states the stronger bound $1/48$ there. The second bound gives
\[
 D_{1/3}(\N_\beta)\ge(3b_2-1)/2>0.04148 .
\]
For successive primes $q_j$ in $\N_\beta$, the second bound also gives
$\limsup_j q_{j+1}/q_j\le1/b_2<2.771$. Indeed, fix $1/4\le a<b_2$ and put $X=q_j/a$.
For all sufficiently large $j$ the interval
$(q_j,q_j/a]$ contains a prime in $\N_\beta$,
so $q_{j+1}/q_j\le1/a$. Letting $a$ tend to $b_2$
from below gives the assertion.
The analogous bound for the first inequality is
$1/b_1=6395/2173$.

For the sets constructed above, the intervals
$(bX_n,X_n]$ contain no primes of $\A$.
The consecutive primes of $\A$ on either side of
each such interval have ratio greater than $1/b$.
This proves sharpness for each single inequality.

\section{Rational targets of growing height}\label{sec:move}
Following Tuma \cite[Theorem~7 and Proposition~15]{T}, we choose
a rational number $\beta_X$ at each cutoff $X$ and use the same
target for all primes up to $X$.
Write $\N_X^*=\N_{\beta_X}$ and $L_X=\log H(\beta_X)$. We omit primes
dividing the denominator of the target from the numerators of the
weighted proportions.
\begin{theorem}\label{moving}
If $L_X=o(X)$, then
\[
 \liminf_{X\to\infty}
 \frac{\#\{p\le X:p\in\N_X^*\}}{\pi(X)}>0.29463231207 .
\]
Under the same hypothesis the corresponding upper limit is at least
$q_*$, and at least $1/2$ unless $\beta_X$ is eventually constant.
Both bounds of Theorem~\ref{interval} hold with $\N_X^*$ inside the count.
For the weighted proportions put
\[
 \rho=\limsup_{X\to\infty}\frac{\log(2+L_X)}{\log X},\qquad
 \sigma=\limsup_{X\to\infty}\frac{\log\log(3+L_X)}{\log\log X}.
\]
The lower limits are at least $q_*(1-\rho)_+$ for $(\log p)/p$
and $q_*(1-\sigma)_+$ for $1/p$, with bound zero for an infinite
parameter. In particular the full bounds hold uniformly for
$H(\beta_X)\le X^K$ with any fixed $K>0$.
\end{theorem}
\begin{proof}
Apply Proposition~\ref{family} at the $69$ scales in the proof of
Theorem~\ref{optimal} and the two scales in Theorem~\ref{interval}.
At each of these scales $y=cX$ we use the same
target $\beta_X$, including when $c>1$.
Since $c>0$ is fixed, $L_X=o(y)$.
The arguments of the two theorems therefore give
the asserted lower bounds for the counts.

For the weighted estimates take $h=h_*$ and put
$Y=(3+L_X)\log X$. We may assume $\rho<1$ for the first estimate
and $\sigma<1$ for the second. In either case $Y<X$ eventually and $L_X=o(Y)$.
For $Y\le y\le X$ we have
$L_X/y\le1/\log X$. Hence the estimate in
Proposition~\ref{family} holds uniformly on this
interval, since otherwise a sequence of exceptions
would contradict the proposition.
Subtracting from the sum over all primes and
integrating with respect to $\dd y/y$ from $Y$ to
$t$, as in Section~\ref{sec:scales}, we obtain
\[
 A_X(t):=\sum_{p\le t,\,p\in\N_X^*}\frac{\log p}{p}
 \ge(q_*-o(1))\log(t/Y)\qquad(Y\le t\le X).
\]
Taking $t=X$ gives the first weighted bound, since
$\limsup\log Y/\log X=\rho$. For the second we use partial summation
to obtain
\[
 \sum_{p\le X,\,p\in\N_X^*}\frac1p\ge
 \int_Y^X\frac{A_X(t)}{t\log^2t}\,\dd t
 \ge(q_*-o(1))\left(\log\frac{\log X}{\log Y}-1+
                     \frac{\log Y}{\log X}\right).
\]
Since $\log Y=\log(3+L_X)+\log\log X$, we have
\[
 \log\log Y=\max\{\log\log(3+L_X),
                   \log\log\log X\}+O(1).
\]
Thus $\limsup\log\log Y/\log\log X=\sigma$.
The normalizations are asymptotic to $\log X$
and $\log\log X$, respectively.
If $H(\beta_X)\le X^K$ with $K$ fixed, then
$L_X\le K\log X$, so $\rho=\sigma=0$.

Suppose now that the upper limit of the proportion is less than
$1/2$. The primes matching $\beta_X$ then have total logarithmic
weight at least $(1/2+\epsilon)X$ for some $0<\epsilon<1/2$ and all
sufficiently large $X$. This follows from the prime number theorem
and $\log\delta_X\le L_X=o(X)$, where $\beta_X=\alpha_X/\delta_X$
is in lowest terms. For $X\le T\le(1+\epsilon)X$, inclusion--exclusion
and the prime number theorem give a total logarithmic
weight of common matching primes of at least
\[
 (1/2+\epsilon)(X+T)-T+o(X)
 \ge (3\epsilon/2+\epsilon^2)X+o(X)
 \ge\epsilon X
\]
for all sufficiently large $X$. Their product is therefore at least
$\exp(\epsilon X)$ and divides
$\alpha_X\delta_T-\alpha_T\delta_X$.
Since the absolute value of this integer is at most
$2\exp(L_X+L_T)=\exp(o(X))$, it must vanish.
Thus $\beta_X=\beta_T$. Repeating the argument on successive intervals shows that
the target is eventually constant. The fixed-target bound then applies.
\end{proof}

\noindent\emph{The height condition.}
For $5<Y\le X$, let $\beta_X$ be the least nonnegative integer
congruent to $B_{p-3}$ modulo each prime $5<p\le Y$.
By the Chinese remainder theorem,
$\beta_X<\prod_{5<p\le Y}p$. Hence the prime number theorem yields
$L_X\le(1+o(1))Y$ as $Y\to\infty$. Taking $Y=X$ shows that a
target of logarithmic height $O(X)$ can match all primes $5<p\le X$.

Even when $L_X=o(X)$, both weighted proportions can tend to zero.
In the same construction take $Y=X/\log X$ and put
$W(t)=\sum_{p\le t}w(p)$ for either weight in Theorem~\ref{main}. Since $W(t)\sim\log t$ or
$W(t)\sim\log\log t$, respectively, and $\log Y\sim\log X$, we have
\[
 0\le\frac{1}{W(X)}\sum_{p\le X,\,p\in\N_X^*}w(p)
 \le 1-\frac{W(Y)}{W(X)}=o(1).
\]

\section*{Use of artificial intelligence}
The author used ChatGPT (OpenAI) and Claude (Anthropic) to assist with
mathematical arguments, computational scripts, and editing of the manuscript.
The author reviewed all content and takes full responsibility for the paper.

\end{document}